\documentclass[12pt]{amsart}
\usepackage{amssymb,latexsym}
\AtBeginDocument{\ifdefined\pdfpagewidth\pdfpagewidth=210mm\pdfpageheight=297mm\fi}
\usepackage[T1]{fontenc}
\usepackage[utf8]{inputenc}
\usepackage{lmodern}
\usepackage[english]{babel}
\usepackage[unicode,hidelinks]{hyperref}
\hypersetup{pdfauthor={Agnieszka Gergont and Łukasz Piasecki},
 pdftitle={Banach-Mazur distances between spaces C(K) and c}}
\newtheorem{thm}{Theorem}[section]
\newtheorem{prop}[thm]{Proposition}
\newtheorem{lem}[thm]{Lemma}

\theoremstyle{remark}

\numberwithin{equation}{section}
\newcommand{\R}{\mathbb R}
\newcommand{\N}{\mathbb N}
\newcommand{\one}{\mathbf{1}}
\newcommand{\e}{\varepsilon}
\newcommand{\norm}[1]{\lVert#1\rVert}
\DeclareMathOperator{\sgn}{sgn}
\newcommand{\step}[1]{\par\smallskip\noindent\textit{#1.}\enspace}
\allowdisplaybreaks[2]
\newcommand{\eps}{\varepsilon}
\newcommand{\av}{\overline f}
\begin{document}
\title[Banach--Mazur distances between spaces $C(K)$ and $c$]
{Banach--Mazur distances\\between spaces $C(K)$ and $c$}
\author{Agnieszka Gergont}
\address[A.~Gergont]{Katedra Metod Ilościowych w Zarządzaniu\newline
\hspace*{\parindent}Wydział Zarządzania, Politechnika Lubelska\newline
\hspace*{\parindent}ul.~Nadbystrzycka~38, 20-618 Lublin, Polska}
\email{a.gergont@pollub.pl}
\author{\L{}ukasz Piasecki}
\address[\L{}.~Piasecki]{Katedra Analizy Matematycznej\newline
\hspace*{\parindent}Wydział Matematyki, Fizyki i Informatyki\newline
\hspace*{\parindent}Uniwersytet Marii Curie-Skłodowskiej\newline
\hspace*{\parindent}pl.~Marii Curie-Skłodowskiej~1, 20-031 Lublin, Polska}
\email{lukasz.piasecki@umcs.pl}
\subjclass[2020]{Primary 46B03, 46E15. Secondary 46B25, 46B45}
\keywords{Banach--Mazur distance, spaces of continuous functions, convergent sequences, ordinal intervals}
\begin{abstract}
We determine the Banach--Mazur distance between the space $c$ of
convergent sequences and every space $C(K)$ isomorphic to~$c$,
where $K$ is compact Hausdorff. This answers a long-lasting
question of C.~Bessaga and A.~Pełczyński in the case where
one of the two~spaces~is~$c$.
\end{abstract}
\maketitle

\section{Introduction and main result}
Let $X$ and $Y$ be two isomorphic Banach spaces. By the
Banach--Mazur distance between $X$ and $Y$ we mean the number
\[
 d(X,Y)=\inf\{\norm T\norm{T^{-1}}\colon T\text{ is an isomorphism
 of }X\text{ onto }Y\}.
\]
In the original definition presented in the celebrated monograph
of \mbox{S.~Banach} \cite{Ban}, the logarithm of this number was used.

Let $K$ be a compact Hausdorff space. As usual, $C(K)$ denotes the
space of all continuous real-valued functions on $K$, furnished
with the maximum norm. Let $c$ be the space of all convergent real
sequences equipped with the supremum norm and let $c_0$ be its
subspace consisting of the sequences converging to zero.
In 1960 C.~Bessaga and A.~Pełczyński \cite[Remark~1]{BP} asked
for the exact values of the Banach--Mazur distances between
isomorphic spaces of continuous functions on countable ordinal
intervals. We consider the case where one of the
spaces is $c$.

Let $\omega$ be the first infinite ordinal. Ordinal intervals carry
the order topology. We identify $c$ isometrically with $C([1,\omega])$
by setting $x(\omega)=\lim\limits_{i} x(i)$.

If $C(K)$ is isomorphic to~$c$, then $K$ is homeomorphic to
$[1,\omega^n k]$ for some $1\le n,k<\omega$. This follows from
the theorems of S.~Mazurkiewicz and
W.~Sierpiński~\cite{MS} and of C.~Bessaga and
A.~Pełczyński~\cite[Theorem~1]{BP}.

In 1968 M.~Cambern \cite{Ca68} proved that
\[
 d(c_0,c)=3.
\]
In 2012 L.~Candido and E.~M.~Galego \cite{CG12} proved that
\begin{equation}\label{oldzero}
 d(c_0,C([1,\omega^n k]))=2n+1\qquad(1\le n,k<\omega).
\end{equation}
For a short, elementary and self-contained proof of the lower estimate
\[
 d(c_0,C([1,\omega^n k]))\ge 2n+1
\]
see M.~Japón, M.~Malec and Ł.~Piasecki \cite{JMP}.
Observe that the right-hand
side of \eqref{oldzero} is independent of $k$. What happens if
$c_0$ is replaced by $c$?

In 1970 Y.~Gordon \cite{Go} proved that $d(c,C([1,\omega k]))\ge3$
for $k\ge2$. He also constructed an isomorphism of $C([1,\omega2])$
onto $c$ with distortion~$3$. Hence
\[
 d(c,C([1,\omega2]))=3.
\]
Until 2025 this was the only known exact value of $d(c,C(K))$ for
$C(K)$ isomorphic but not isometric to~$c$ (see \cite{MP}).

In 2013 Candido and Galego \cite{CG13} obtained
\[
\begin{aligned}
 3&\le d(c,C([1,\omega k]))\le 2+\sqrt5 &&(k\ge2),\\
 2n-1&\le d(c,C([1,\omega^n]))\le n+\sqrt{(n-1)(n+3)}
       &&(n\ge2),\\
 2n+1&\le d(c,C([1,\omega^n k]))\le n+1+\sqrt{n(n+4)}
       &&(n,k\ge2).
\end{aligned}
\]
They conjectured, in particular, that for $k\ge3$ the distance
$d(c,C([1,\omega k]))$ is one of the numbers $3$, $4$ and $2+\sqrt5$.

An isomorphism of $C([1,\omega3])$ onto $c$ of distortion less than $4$
was found by a computer experiment in the first author's PhD thesis
\cite[Example~2.1.12]{AG}. For a construction giving $4$, see
J.~Havelka \cite{H}. In \cite{GP} we proved
that, for $k\ge3$,
\begin{equation}\label{gp}
 d(c,C([1,\omega k]))\ge 3+\frac{\sqrt{3k^2-2k+1}-k-1}{k}.
\end{equation}
Together with the isomorphism given in \cite{GP}, this yielded
\[
 3<3+\frac{\sqrt{22}-4}{3}\le d(c,C([1,\omega3]))
       \le\frac{7659}{1930}<4.
\]
Consequently, we answered in the negative the question posed
in 1968 by A.~Pełczyński \cite[Problem~28]{P} as to whether
the Banach--Mazur distance between any two isomorphic spaces
$C(K)$ and $C(L)$ is an integer.

A numerical search among operators given by matrices as in
\cite[Remark~3.2]{GP} gave a distortion of approximately $3.876$
(see also \cite{AGcode}). In \cite[Section~6]{KP},
M.~Korpalski and G.~Plebanek state the following estimates
\[
 3.53125\le d(c,C([1,\omega3]))\le 3.87513.
\]
They also report that the same upper bound was obtained by M.~Cúth.

In 2025 M.~Malec and the second author \cite{MP} determined the
exact values of the Banach--Mazur distances between $c$ and
$C([1,\omega^n])$ for every $n\ge2$. The crucial step was to
prove that every isomorphism $T$ of $C([1,\omega^n])$ onto $c$
satisfies
\[
 \norm{T}\norm{T^{-1}}\ge n+\sqrt{(n-1)(n+3)}\qquad(n\ge2)
\]
(see \cite[Theorem~3.1]{MP}). Thus the isomorphisms constructed
twelve years earlier by Candido and Galego \cite[Theorem~1.4(b)]{CG13}
turned out to be optimal.

Let us return to \eqref{gp}. The right-hand side tends to
$2+\sqrt3$ as $k$ tends to infinity. We shall show that this
limiting value is the exact distance already for $k=3$ and that
the distance remains unchanged for every $k>3$. More generally,
we obtain the following result.

\begin{thm}\label{main}
Let $1\le n,k<\omega$. Then
\begin{equation}\label{formula}
 d\big(c,C([1,\omega^n k])\big)=
 \begin{cases}
 n+\sqrt{(n-1)(n+3)},& k=1,\\[3pt]
 \dfrac{2n+3+\sqrt{4n^2+4n-7}}{2},& k=2,\\[6pt]
 n+1+\sqrt{n(n+2)},& k\ge3.
 \end{cases}
\end{equation}
In each case the infimum in the definition of the distance is attained.
\end{thm}

Thus the new cases of \eqref{formula} are $n\ge2$, $k=2$ and
$n\ge1$, $k\ge3$. For $n,k\ge2$ the distance is strictly between
$2n+1$ and $2n+2$. This also settles Conjecture~1.1(c) of
\cite{CG13} in the negative. We give both the estimates valid for
every isomorphism and explicit isomorphisms attaining them.

In particular,
\[
 d(c,C([1,\omega3]))=d(c,C([1,\omega k]))=2+\sqrt3\qquad(k\ge3).
\]
Denote the three numbers on the right-hand side of \eqref{formula}
by $A_n$, $B_n$ and $U_n$, respectively.

\subsection*{Methodology}
OpenAI's ChatGPT (including GPT-6.3~Astra) and Codex contributed
substantially to the construction of the isomorphisms, the development
and checking of the proofs, and the preparation of the manuscript and
the accompanying Lean formalisation.

\subsection*{Data access statement}
The Lean project \texttt{banach-mazur-c}, version
0.2.0, accompanies this paper as ancillary material. It includes
a formal proof of Theorem~\ref{main} with attainment, a dependency
manifest and verification instructions. It uses Lean and Mathlib v4.19.0. The reduction to
ordinal intervals and the comparison with the literature are
outside the formalisation. No empirical data were used.

\section{The upper estimates}\label{upper}
\subsection{Three convergent sequences}
In \cite[Remark~3.2]{GP} we assigned three consecutive terms of
the image of $f\in C([1,\omega3])$ to each triple
\[
 \big(f(n),f(\omega+n),f(\omega2+n)\big),\qquad 1\le n<\omega.
\]
Here we pair $f(n)$ with $f(\omega2+2n-1)$ and $f(\omega+n)$
with $f(\omega2+2n)$.

Put $t=2+\sqrt3$ and $h=(t-1)/2$. Define $S\colon C([1,\omega3])\to c$ by
\[
\begin{aligned}
 S(f)(1)&=tf(\omega),\\
 S(f)(2)&=tf(\omega2),\\
 S(f)(\omega)&=f(\omega3),\\
 S(f)(4n-1)&=f(\omega2+2n-1)+h\big(f(n)-f(\omega)\big),\\
 S(f)(4n)&=f(\omega2+2n-1)-h\big(f(n)-f(\omega)\big),\\
 S(f)(4n+1)&=f(\omega2+2n)+h\big(f(\omega+n)-f(\omega2)\big),\\
 S(f)(4n+2)&=f(\omega2+2n)-h\big(f(\omega+n)-f(\omega2)\big),
\end{aligned}
\]
where $1\le n<\omega$. The half-sums give $f(\omega2+2n-1)$ and
$f(\omega2+2n)$, and the half-differences divided by $h$ give
$f(n)-f(\omega)$ and $f(\omega+n)-f(\omega2)$, respectively.
Thus $S$ maps $C([1,\omega3])$ isomorphically onto $c$, with
$\norm S\le t$ and $\norm{S^{-1}}\le1$, since $1/t+1/h=1$.

Let $3\le k<\omega$ and $f\in C([1,\omega k])$. For $0\le i<k-1$
put $p_i=\omega(i+1)$ and $S(f)(i+1)=tf(p_i)$.
If $l\ge1$, $0\le i<k-1$ and $j=(k-1)(l-1)+i+1$, in positions
$k+2j-2$ and $k+2j-1$ we write, respectively,
\[
 f(\omega(k-1)+j)\ \pm\ h\big(f(\omega i+l)-f(p_i)\big).
\]
The limit is $f(\omega k)$. As before, each pair gives a term of
the last sequence and a difference from one of the other $k-1$
limits. Hence $d(c,C([1,\omega k]))\le U_1$.

\subsection{Differences of values of a continuous function}
For $1\le n,k<\omega$ and $0\le i<k$ put
\[
 I_i=[\omega^n i+1,\omega^n(i+1)],\qquad p_i=\omega^n(i+1).
\]
Each $I_i$ is clopen in $[1,\omega^n k]$ and is homeomorphic to
$[1,\omega^n]$. In $[1,\omega^p]$, $p\ge1$, the intervals
\begin{equation}\label{children}
 [\omega^{p-1}(l-1)+1,\omega^{p-1}l],\qquad l=1,2,\ldots,
\end{equation}
are disjoint and clopen and their union is $[1,\omega^p)$.
Every neighbourhood of $\omega^p$ contains all but finitely many
of them. For $p=1$ these intervals are singletons.

For each $I_i$ take the pairs $(p_i,v)$, where $v$ runs through
the right endpoints of its subintervals in \eqref{children}.
Call these pairs of the first level. Repeat the same operation
inside each subinterval until singletons are reached. Denote the
set of all the pairs by $\mathcal E$. For $e=(v,w)$ put
$\Delta_e f=f(w)-f(v)$. Every $u\in I_i$ is reached from $p_i$
by a unique finite succession $P(u)$ of such pairs, possibly empty.
In particular,
\begin{equation}\label{path}
 f(u)=f(p_i)+\sum_{e\in P(u)}\Delta_e f,\qquad |P(u)|\le n.
\end{equation}

\begin{lem}\label{diff}
The numbers $f(p_i)$ and $(\Delta_e f)_{e\in\mathcal E}$ determine
$f$ uniquely. Arbitrary real endpoint values and a family of
differences determine a continuous function if and only if the
family belongs to $c_0(\mathcal E)$.
\end{lem}
\begin{proof}
It suffices to consider one $I_i$. For $n=1$ the assertion is the
definition of convergence. Assume it for $n-1$. To prove the
necessity we argue as in \cite[Proposition~3.4]{CG13} (see also
\cite[Proposition~3.5]{CG13}). Given $\e>0$,
continuity at $p_i$ gives $|f(u)-f(p_i)|<\e/2$ throughout all
but finitely many of the first-level subintervals. There, both
the first differences and all the differences within the
subintervals have modulus less than $\e$. On the remaining
subintervals apply the induction hypothesis.

Conversely, define $f$ by \eqref{path}. The induction hypothesis
gives continuity within every first-level subinterval. Only
finitely many pairs have a prescribed difference of modulus
at least $\e/n$. Outside the finitely many subintervals to which
these pairs lead or belong, \eqref{path} gives
$|f(u)-f(p_i)|<\e$. This proves continuity at $p_i$.
\end{proof}

\subsection{At least three intervals}
Let $n\ge2$ and $k\ge3$. We can now use a convergent sequence
without having to distinguish one of the $k$ endpoints. Indeed,
\[
 C([1,\omega^n k])\equiv c\oplus_\infty C([1,\omega^n k])
\]
isometrically, since $[1,\omega]$ is clopen and
$\xi\mapsto\omega+\xi$ maps $[1,\omega^n k]$ order-isomorphically
onto $(\omega,\omega^n k]$.
Put $t=U_n$, $h=(t-1)/2$ and write $\mathcal E=\{e_1,e_2,\ldots\}$.
For $(z,f)\in c\oplus_\infty C([1,\omega^n k])$ define $g=T(z,f)$ by
\begin{equation}\label{pairing}
 \begin{aligned}
 g(i+1)&=tf(p_i) &&(0\le i<k),\\
 g(k+2l-1)&=z(l)+h\Delta_{e_l}f &&(l\ge1),\\
 g(k+2l)&=z(l)-h\Delta_{e_l}f &&(l\ge1).
 \end{aligned}
\end{equation}
By Lemma~\ref{diff}, $g\in c$ and $g(\omega)=z(\omega)$.
Conversely, an arbitrary $g\in c$ gives
\[
 \begin{aligned}
 z(l)&=\tfrac12\big(g(k+2l-1)+g(k+2l)\big),\\
 \Delta_{e_l}f&=\tfrac1{2h}\big(g(k+2l-1)-g(k+2l)\big).
 \end{aligned}
\]
The differences tend to zero and the endpoint values are known.
By \eqref{path}, $\norm T\le t$ and $\norm{T^{-1}}\le1$, since
\[
 1+2h=t,\qquad \frac1t+\frac nh=1.
\]
Thus $(t-1)^2=2nt$. This is the only change in the choice of
the coefficients required by the passage from one level to $n$.

\subsection{One interval}
For completeness we give a form of the construction yielding the
upper bound in \cite[Theorem~1.4(b)]{CG13}. Take $t=A_n$,
$p=\omega^n$ and
\[
 h_e=\begin{cases}
 (t+1)/2&\text{at the first level},\\
 (t-1)/2&\text{at the other levels}.
 \end{cases}
\]
We index the terms of a sequence in $c$ by the elements of $\mathcal E$.
For $f\in C([1,\omega^n])$ define
\begin{equation}\label{oneop}
 T(f)(\omega)=f(p),\qquad T(f)(e)=f(p)+h_e\Delta_e f.
\end{equation}
For $n=1$ this gives the identity with the natural enumeration.
For $n\ge2$ we may take the larger first coefficient since for
$e=(p,v)$ the coefficient of $f(p)$ reduces to $-(t-1)/2$.
The estimate for the inverse follows from \eqref{path}, since
\[
 \sum_{e\in P(u)}\frac1{h_e}\le\frac2{t+1}+\frac{2(n-1)}{t-1}=1
 \qquad(n\ge2).
\]
Indeed, $f(u)$ is a convex combination of $T(f)(\omega)$ and
$T(f)(e)$, $e\in P(u)$. Hence $d(c,C([1,\omega^n]))\le A_n$.

\subsection{Two intervals}
Let $t=B_n$, $q=t/(t-1)$, $p_+=\omega^n$ and $p_-=\omega^n2$.
To recover two endpoint values from one
limit we reserve the first term for their difference. Define
\begin{equation}\label{twoval}
 T(f)(1)=\frac t2\big(f(p_+)-f(p_-)\big),\quad
 T(f)(\omega)=\frac q2\big(f(p_+)+f(p_-)\big).
\end{equation}
We index the remaining terms by the elements of $\mathcal E$.
For pairs from both intervals put
\begin{equation}\label{twop}
 T(f)(e)=T(f)(\omega)+h_e\Delta_e f,\qquad
 h_e=\begin{cases}
 t/2&\text{at the first level},\\
 (t-q)/2&\text{otherwise}.
 \end{cases}
\end{equation}
For $e=(p_+,v)$ the right-hand side is
$(q-t)f(p_+)/2+qf(p_-)/2+tf(v)/2$, and similarly for $p_-$. This
accounts for the larger coefficient at the first level.
For $u$ in the interval ending at $p_\sigma$, $\sigma=\pm1$,
we have
\[
 T^{-1}(g)(u)=\frac{\sigma g(1)}t+
 \left(\frac1q-\sum_{e\in P(u)}\frac1{h_e}\right)g(\omega)
                       +\sum_{e\in P(u)}\frac{g(e)}{h_e}.
\]
The choice $1/q+1/t=1$ leaves the condition
\[
 \sum_{e\in P(u)}\frac1{h_e}\le
 \frac2t+\frac{2(n-1)}{t-q}=\frac1q.
\]
The last equality is equivalent to
\begin{equation}\label{eqB}
 (t-3)(t-2)=2(n-1)(t-1),
\end{equation}
whose larger root is $B_n$. This gives $d(c,C([1,\omega^n 2]))\le B_n$.

\section{Auxiliary results}\label{lower}
Let $T$ be an arbitrary isomorphism of $C([1,\omega^n k])$ onto $c$.
Replacing $T$ by $\norm{T^{-1}}T$ we may assume that
$\norm{T^{-1}}=1$. Put
\[
 r=\norm T,\qquad L(f)=T(f)(\omega),\qquad Q=\norm L.
\]
Then
\begin{equation}\label{increase}
 \norm f\le\norm{T(f)}\le r\norm f,\qquad 1\le Q\le r,
\end{equation}
where $Q\ge1$ follows from $L(T^{-1}\one)=1$.

\subsection{Disjoint supports}
Throughout this section we may replace $[1,\omega^n k]$
by any compact Hausdorff space $K$.
For a clopen set $V\subset K$ put
\[
 w(V)=\sup\{L(f)\colon f\in C(K),\ \norm f\le1,\
                       f|_{K\setminus V}=0\}.
\]
Clearly we may replace $L(f)$ by $|L(f)|$ in this definition.

\begin{lem}\label{weights}
Let $V_1,\ldots,V_d$ be disjoint clopen subsets of $K$. Then
\[
 w\Big(\bigcup_{i=1}^d V_i\Big)=\sum_{i=1}^d w(V_i).
\]
If $\norm H\le1$, $0\le a_i\le1$ and $|H|\le1-a_i$ on $V_i$, then
\begin{equation}\label{loss}
 L(H)+\sum_{i=1}^d a_i w(V_i)\le Q.
\end{equation}
If $(f_i)$ is a sequence in the unit ball of $C(K)$ and
$f_if_l=0$ for $i\ne l$, then $T(f_i)$ tends to zero uniformly
on each finite subset of $[1,\omega]$.
\end{lem}
\begin{proof}
For the equality, restrict an admissible function to each $V_i$
and extend by zero. Conversely, admissible functions $f_i$ on the
individual sets can be added without increasing the norm above
one. The same is true of $H+\sum_i a_i f_i$ under the hypotheses
of \eqref{loss}. Taking suprema gives both assertions.
Finally, at any fixed coordinate $\alpha$ we have
\[
 \sum_{i=1}^d |T(f_i)(\alpha)|
 =T\Big(\sum_{i=1}^d\sgn(T(f_i)(\alpha)) f_i\Big)(\alpha)\le r.
\]
Let $d\to\infty$ and use the finiteness of the set of coordinates.
\end{proof}

In particular $w(V_i)\to0$ for disjoint clopen sets $V_i$.
Moreover, since $w(K\setminus V)=Q-w(V)$, for every $\e>0$
there is an $h$ in the unit ball of $C(K)$ such that
\begin{equation}\label{off}
 h|_V=0,\qquad L(h)>Q-w(V)-\e.
\end{equation}

\subsection{Successive choices of intervals}
We combine the choice of nested sets in
\cite[Proposition~2.1]{CG13} with a modification of the test
functions used in \cite[Step~3 of the proof of Theorem~3.1]{MP}
(see also \cite[pp.~25--26]{M}). In the induction step, the role
of the restriction of $T^{-1}(\mathbf{1})$ to the complement of
a suitably chosen interval is played by a function in the unit
ball of $C(K)$ vanishing on that interval and whose image under
$T$ has limit arbitrarily close to $Q$.

Write $P_0(W)$ if $W\ne\varnothing$. Inductively, $P_p(W)$ means
that $W$ contains infinitely many disjoint clopen sets $W_i$
satisfying $P_{p-1}(W_i)$. By \eqref{children}, $P_n(W)$ holds
for any clopen neighbourhood $W$ of $p_i$ in $I_i$.

\begin{lem}\label{gain}
Suppose that $p\ge1$, $W$ is clopen and $P_p(W)$ holds. Let
$u,v,h\in C(K)$, $s\in\R$ and $R,a,b>0$. Assume that
\begin{align}
 &u|_W\ge s,\quad v|_W=1,\quad \norm{T(u)}<R,\label{g1}\\
 &|v|+|h|\le1,\label{g2}\\
 &2|L(u)|+a\big(r+|L(v)|-|L(h)|\big)<2R,\label{g3}\\
 &2|L(u)|+b(r-Q)<2R.\label{g4}
\end{align}
Then
\begin{equation}\label{add}
 s+a+(p-1)b<R.
\end{equation}
\end{lem}
\begin{proof}
Take $W_i$ as in the definition of $P_p(W)$ and let $z_i=\chi_{W_i}$.
Since $v=1$ and $h=0$ on $W_i$, we have
$\norm{2z_i-v\pm h}\le1$ for both signs. The equality
$\max\{|x+y|,|x-y|\}=|x|+|y|$ gives, at each coordinate,
\begin{equation}\label{sign}
 2|T(z_i)|\le r+|T(v)|-|T(h)|.
\end{equation}
Consequently $2|T(u+az_i)|$ does not exceed
\[
 2|T(u)|+a\big(r+|T(v)|-|T(h)|\big).
\]
This bound is independent of $i$. By \eqref{g3} its
limit is less than $2R$. Thus we can fix $M$ and
$\delta>0$ so that $|T(u+az_i)(l)|\le R-\delta$ for all $i$
and $M<l\le\omega$. On the first $M$ coordinates
use Lemma~\ref{weights} and \eqref{g1}. We obtain
$\norm{T(u+az_i)}<R$ for all sufficiently large $i$.
For $p=1$, evaluation at any point of $W_i$ and \eqref{increase}
give $s+a<R$.

Suppose that $p\ge2$ and the assertion holds for $p-1$.
Choose $\e>0$ such that
\[
 (2a+3b)\e<2R-2|L(u)|-b(r-Q).
\]
Take $i$ sufficiently large to have also $w(W_i)<\e$. By \eqref{off} choose $h'$ vanishing on $W_i$ with
$\norm{h'}\le1$ and $L(h')>Q-2\e$. Put
\[
 u'=u+az_i,\quad v'=z_i,\quad s'=s+a,\quad a'=b.
\]
We have $|L(u')|\le |L(u)|+a\e$ and $|L(v')|<\e$.
Hence the left-hand sides of both \eqref{g3} and \eqref{g4}
for the new functions are bounded by
$2|L(u)|+b(r-Q)+(2a+3b)\e$. Applying the induction
hypothesis on $W_i$ gives $(s+a)+b+(p-2)b<R$.
\end{proof}

\subsection{Changing the limit}
Put $H_M=T^{-1}(\chi_{[M,\omega]})$.
The interval $[M,\omega]$ is clopen for every positive integer
$M$. Thus $\norm{H_M}\le1$ and $L(H_M)=1$. For $d\in\R$ we have
\begin{equation}\label{cut}
 T(f-L(f)H_M+dH_M)(l)=
 \begin{cases}
 T(f)(l),&l<M,\\
 T(f)(l)-L(f)+d,&M\le l\le\omega.
 \end{cases}
\end{equation}
Given a finite family $\mathcal F\subset C(K)$ and $\e>0$,
we may choose $M$ so that $|T(f)(l)-L(f)|<\e$ for all
$f\in\mathcal F$ and $M\le l\le\omega$. This variation on the use of $T^{-1}(\one)$ in \cite{GP,MP}
allows us to change the limit without disturbing the initial
coordinates.

\section{The lower estimates for \texorpdfstring{$n\ge2$}{n at least 2}}\label{high}

Let $n\ge2$ and let $T$, $L$, $r$ and $Q$ be as in
Section~\ref{lower}. For $k=1$ the lower estimate of Malec and
Piasecki \cite[Theorem~3.1]{MP} follows from Lemma~\ref{gain}.
Indeed, let $t>r$ and take $p=n$, $W=I_0$, $R=t$,
$u=h=0$, $v=\one$, $s=0$, $a=2t/(t+Q)$ and $b=2t/(t-Q)$.
We obtain
\[
 1>\frac2{t+Q}+\frac{2(n-1)}{t-Q}
    \ge\frac2{t+1}+\frac{2(n-1)}{t-1},
\]
since the middle expression is increasing in $Q$ for $1\le Q<t$.
It follows that $r\ge A_n$.

\subsection{Two intervals}
If $k\ge2$, Gordon's dimension argument \cite{Go} gives a function
$u$ of norm one, constant on each of the intervals $I_i$, with
$L(u)=0$. In order to obtain $B_n$ we shall use the difference
between the moduli of two values of $L$.

\begin{prop}\label{two}
Let $n\ge2$ and $k\ge2$. Then $d(c,C([1,\omega^n k]))\ge B_n$.
\end{prop}
\begin{proof}
Partition $[1,\omega^n k]$ into two non-empty unions $V,W$ of the intervals
$I_i$. Put $v=\chi_V$, $w=\chi_W$ and suppose that
$|L(v)|\le |L(w)|$. Let $d=|L(w)|-|L(v)|$, $Q=\norm L$ and $t=B_n$.
Recall that $t>3$ and \eqref{eqB} holds.
Suppose that $r<t$. We first show that
\begin{equation}\label{twoprice}
 Q\ge\frac{t-d}{t-1}.
\end{equation}
Choose signs so that $f=\pm v\pm w$ satisfies $|L(f)|=d$.
Fix $r<s<t$. Using \eqref{cut} with $d$ there replaced by
$\pm s$, take $M$ sufficiently large that the norms of both
images are at most $t$. Write $H=H_M$. Since $|f(x)|=1$ everywhere,
\[
 t\ge |f(x)-L(f)H(x)|+s|H(x)|
      \ge1+(s-d)|H(x)|.
\]
It follows from $1=L(H)\le Q\norm H$ that $Q\ge(s-d)/(t-1)$.
Letting $s\uparrow t$ proves \eqref{twoprice}.

If $L(w)\ne0$, put $u=v-L(v)w/L(w)$, and otherwise put $u=v$.
Then $\norm u=1$, $u|_V=1$ and $L(u)=0$. Apply Lemma~\ref{gain}
on $V$ with $p=n$, $R=t$, $s=1$, $h=w$ and
\[
 a=\frac{2t}{t-d},\qquad b=\frac{2t(t-1)}{t(t-2)+d}.
\]
Indeed, $r-d<t-d$ and $r-Q<t-(t-d)/(t-1)$. Hence
$1+a+(n-1)b<t$. On the other hand, by \eqref{eqB},
\[
 1+a+(n-1)b-t
    =\frac{d(d+t)(t-1)}{(t-d)(t(t-2)+d)}\ge0,
\]
a contradiction.
\end{proof}

\subsection{At least three intervals}\label{three}
\begin{thm}\label{threeclaim}
Let $n\ge2$ and $k\ge3$. Then $d(c,C([1,\omega^n k]))\ge U_n$.
\end{thm}
\begin{proof}
Suppose that an isomorphism $T$ of $C([1,\omega^n k])$ onto $c$ with
$\norm{T^{-1}}=1$ satisfies $r=\norm T<t=U_n$. Put
$Q=\norm L$. Recall that
\begin{equation}\label{eqU}
 1\le Q\le r<t,\qquad (t-1)^2=2nt.
\end{equation}
In the proof of \eqref{gp}, information about $T^{-1}(\one)$ was
obtained by considering several of the intervals $I_i$ together.
Here it will suffice to use three of them. We first find an
interval on which the modulus of $H_M$ is bounded away from $1$.
We then choose a neighbourhood of a different endpoint and use
both estimates in \eqref{loss}.

\step{Step 1. Choice of two disjoint clopen sets}
Let $\mathcal V_i$ consist of the clopen sets $V$ satisfying
$p_i\in V\subseteq I_i$. Put
\[
 x=\inf\{w(V)\colon V\in\mathcal V_0\cup\mathcal V_1\cup\mathcal V_2\}.
\]
By Lemma~\ref{weights},
\begin{equation}\label{3x}
 0\le 3x\le w(I_0)+w(I_1)+w(I_2)\le Q.
\end{equation}
Choose
\[
 s=\frac{t+r}2,\quad \eta=\frac{t-s}{2t},\quad
 \rho=\frac{t-r}{4t},\quad e=\frac{\rho}{3+2t}.
\]
Fix $V\in\mathcal V_i$ with $w(V)<x+e$, $i\in\{0,1,2\}$.
Of the two remaining intervals at least one, say $B$, satisfies
$w(B)\le Q/2$. Let $v=\chi_V$, $z=\chi_B$. By \eqref{off} choose
$h,g$ in the unit ball with
\[
 \begin{aligned}
 h|_V&=0,& L(h)&>Q-w(V)-e,\\
 g|_B&=0,& L(g)&>Q-w(B)-\eta\ge |L(z)|-\eta.
 \end{aligned}
\]

\step{Step 2. An estimate on $B$}
For $\sigma=\pm1$ put $\varphi_\sigma=z+\sigma g$ and
$\psi_\sigma=v+\sigma h$. All four functions have norm one.
Choose $M$ so that $|T(F)(l)-L(F)|<\eta$ for $M\le l\le\omega$
and each of these functions $F$. Put $H=H_M$. By \eqref{cut},
\begin{align*}
 \norm{T(\varphi_\sigma-L(\varphi_\sigma)H\pm sH)}&<s+\eta,\\
 \norm{T(\psi_\sigma-L(\psi_\sigma)H)}&<t .
\end{align*}
For each $y\in B$ take $\sigma$ such that $\sigma H(y)=-|H(y)|$
and use $-s\sigma H$ in the first inequality. By \eqref{increase},
\[
 s+\eta>1-L(z)H(y)+(L(g)+s)|H(y)|
              \ge1+(s-\eta)|H(y)|.
\]
As $|H(y)|\le1$ and $2\eta=1-s/t$, this gives
\begin{equation}\label{cap}
 |H(y)|\le1-1/t\qquad(y\in B).
\end{equation}

\step{Step 3. An estimate near $p_i$}
Let $\beta=\min\{1,|H(p_i)|+e\}$. This time fix one sign $\sigma$
so that $H(p_i)=-\sigma |H(p_i)|$. By continuity there exists
$W\in\mathcal V_i$, $W\subseteq V$, with $|H(y)-H(p_i)|<e$ for
$y\in W$. Thus $|H(y)|\le\beta$ and $|H(y)+\sigma\beta|\le2e$ on
$W$. Since $B\cap W=\varnothing$, $L(H)=1$ and both $w(B)$ and
$w(W)$ are at least $x$, \eqref{loss} and \eqref{cap} give
\begin{equation}\label{cost}
 1+(1-\beta)x+x/t\le Q.
\end{equation}
Now let $f=v+\sigma h$ and $u=f-L(f)H$. We have
$\norm{T(u)}<t$, $L(u)=0$ and, for $y\in W$,
\begin{align*}
 u(y)&=1+\sigma\beta L(f)-L(f)(H(y)+\sigma\beta)\\
     &\ge1+\beta(L(h)-|L(v)|)-2te\\
     &\ge1+(Q-2x)\beta-\rho .
\end{align*}
Here we used $L(h)-|L(v)|>Q-2x-3e$.

\step{Step 4. Choice of the coefficients}
Let $P=t-Q+2x$. Then $0<P\le t$. Apply Lemma~\ref{gain} on $W$
with $p=n$, $R=t$, the above $v,h$ and
\[
 s_0=1+(Q-2x)\beta-\rho,\quad
 a=\frac{2t}{P}+\rho,\quad b=\frac{2t}{t-Q},
\]
using $s_0$ in place of $s$. Indeed,
\[
 r+|L(v)|-|L(h)|<P-4t\rho+3e<P-2t\rho
\]
and
$a(P-2t\rho)=2t+\rho(P-4t^2/P)-2t\rho^2<2t$.
Also $b(r-Q)<2t$. The extra term $\rho$ in $a$ cancels the
error in $s_0$. We conclude that
\begin{equation}\label{combined}
 1+(Q-2x)\beta+\frac{2t}{t-Q+2x}+\frac{2(n-1)t}{t-Q}<t .
\end{equation}

\step{Step 5. Contradiction}
Put $d=Q-1$ and $V_0=t-Q$. Then $V_0+d=t-1$ and $Q-2x\ge x$.
By \eqref{combined} and \eqref{eqU},
\[
 V_0>\frac{2(n-1)t}{t-1}=\frac{n-1}{n}(t-1)\ge\frac{t-1}{2}.
\]
Multiplying \eqref{combined} by $V_0$ and writing
$2tV_0/(V_0+2x)=2t-4tx/(V_0+2x)$, we get
\begin{equation}\label{impossible}
 V_0(Q-2x)\beta+(t-1)d<\frac{4tx}{V_0+2x}.
\end{equation}
In particular $x>0$. As $4t\le(t-1)^2$, we have
$d(V_0+2x)<(t-1)x$. First $V_0>(t-1)/2$ gives $d<2x$.
Thus $V_0+2x>t-1$ and the same inequality gives $d<x$.
Now $3d<3x\le1+d$, so $d<1/2$ and
$V_0/t=1-(1+d)/t>1/2>d$.

Finally \eqref{cost} says that $x\beta+d\ge x+x/t$. Hence
\begin{align*}
 V_0(Q-2x)\beta+(t-1)d
 &\ge V_0(x\beta+d)+d^2\\
 &\ge V_0x+V_0x/t+d^2\\
 &\ge (V_0+d)x=(t-1)x\ge\frac{4tx}{V_0+2x}.
\end{align*}
This contradicts \eqref{impossible}.
\end{proof}

For $n=1$ the last summand in \eqref{combined} disappears and
$(t-1)^2=2t$. Neither of the two estimates used at the beginning
of Step~5 is then available. We return to this case in
Section~\ref{first}.

\section{The lower estimates for \texorpdfstring{$n=1$}{n = 1}}\label{first}
By Gordon's theorem \cite{Go},
$d(c,C([1,\omega2]))=3$. In view of Section~\ref{upper}, the proof of
Theorem~\ref{main} will be complete once we prove the following
assertion.

\begin{thm}\label{heightone}
If $3\le k<\omega$, then $d(c,C([1,\omega k]))\ge 2+\sqrt3$.
\end{thm}

\subsection{The common part of the proof}
\begingroup
\setlength{\abovedisplayskip}{7pt plus 2pt minus 4pt}
\setlength{\belowdisplayskip}{\abovedisplayskip}
Put $K=[1,\omega k]$ and $t=2+\sqrt3$. In what follows $n$ denotes
a positive integer indexing a term of a convergent sequence.
Suppose, to the contrary, that there is an isomorphism $T$ of $C(K)$ onto $c$ such that
\[
 \norm{T^{-1}}=1,\qquad \rho=\norm T<t.
\]
Write $L(f)=T(f)(\omega)$ and $Q=\norm L$. Since $L(T^{-1}\one)=1$, we have $Q\ge1$. For $0\le m<k$ and $1\le n<\omega$ put
\[
 p_m=\omega(m+1),\quad q_{m,n}=\omega m+n,\quad
 h_{m,n}=\chi_{[q_{m,n},p_m]},\quad e_{m,n}=\chi_{\{q_{m,n}\}}.
\]
The intervals $[q_{m,n},p_m]$ are clopen. For $1\le i\le\omega$ set
\[
 \alpha_{i,m}=\lim_{n\to\infty}T(h_{m,n})(i),\qquad
 \theta_m=\alpha_{\omega,m}.
\]
Indeed, testing on finite signed sums of $e_{m,n}$ gives $\sum_n|T(e_{m,n})(i)|\le\rho$, and $h_{m,n}-h_{m,n+1}=e_{m,n}$. Changing signs on whole intervals and permuting them, we may assume that
\[
 0\le x=\theta_0\le y=\theta_1\le\cdots\le\theta_{k-1}.
\]
The disjointness of the intervals gives
\begin{equation}\label{rows}
 \sum_{m=0}^{k-1}|\alpha_{i,m}|\le\rho,\qquad \sum_{m=0}^{k-1}\theta_m\le Q.
\end{equation}

\step{Step 1. Changing the value at an isolated point}
Fix $m$ and write $h_N=h_{m,N}$, $e_n=e_{m,n}$ and $p=\theta_m$. Choose $\eta_N$ in the unit ball of $C(K)$ so that
\[
 \eta_N h_N=0,\qquad L(\eta_N)\longrightarrow Q-p.
\]
To see that this is possible, let $Q_N$ be the supremum of $L(u)$ over the unit ball subject to $uh_N=0$. Then $Q_N+L(h_N)\le Q$. For each $v$ in the unit ball,
\[
 Q_N\ge L(v-vh_N)\longrightarrow L(v)-v(p_m)p\ge L(v)-p,
\]
since $\norm{(v-v(p_m))h_N}\to0$. Thus $Q_N\to Q-p$.

Let $\norm f\le1$ and let $f$ be equal to $1$ on a neighbourhood of $p_m$. We claim that for $s>1$,
\begin{equation}\label{local}
 \norm{T(f)}<s\quad\Longrightarrow\quad
 2s\le |2L(f)+(s-1)p|+(s-1)(\rho-Q+p).
\end{equation}
Indeed, for large $n$, $\norm{f+(s-1)e_n}=s$. Take $i_n$ at which the norm of its image is attained. Then $i_n\to\omega$, since $T(e_n)(i)\to0$ for every fixed $i$ and $\norm{T(f)}<s$. For $n\ge N$ we have $\norm{2e_n-h_N\pm\eta_N}=1$, whence
\[
\begin{aligned}
 2s&\le 2\big|T(f+(s-1)e_n)(i_n)\big|\\
 &\le \big|2T(f)(i_n)+(s-1)T(h_N)(i_n)\big|
       +(s-1)\big(\rho-T(\eta_N)(i_n)\big).
\end{aligned}
\]
Letting first $n$ and then $N$ tend to infinity proves \eqref{local}.

Put $b=\sqrt3$, $W=1/b=(t-1)/(t+1)$, $a=1-W$ and $r=Q-x$. Apply \eqref{local} with $m=0$, $s=t$ and
\[
 f=h_N-\lambda\eta_N,\qquad 0\le\lambda\le1.
\]
For $\lambda=1$ the choice of the test function is similar to
that in the proof of \cite[Lemma~B.1]{KP}. Letting $N\to\infty$ gives
\[
 2t< |(t+1)x-2\lambda r|+(t-1)(t-r).
\]
The minimum of the modulus is $\max\{0,(t+1)x-2r\}$. Since
$t(t-3)=t-1$, this gives
\begin{equation}\label{alt}
r<1\qquad\text{or}\qquad Q-2x<W.
\end{equation}
In particular, $r<1$ if $x\le a$, and $Q-2x<W$ if $x>a$.
In the first case $Q<1+a<b$, and in the second $Q<2x+W\le
2Q/3+W$, so $Q<3W=b$. Also $\theta_m<1$ for each $m$.
Put
\begin{equation}\label{constants}
 e=b-Q>0,\quad V=t-Q=2+e,\quad
 D_m=e+2\theta_m,\quad C_m=\frac{V}{D_m}>1.
\end{equation}

\step{Step 2. Averages of characteristic functions}
A point at which $T(h_{m,N})$ attains its norm may depend on $N$.
To find a fixed coordinate with a sufficiently large limiting
coefficient, we apply \eqref{local} to averages of functions
which are equal to one on a common neighbourhood of $p_m$.

\begin{lem}\label{avg}
Let $(g_N)$ be a bounded sequence in $c$ such that $g_N(i)\to a_i$ for every $1\le i\le\omega$. If $|a_i|\le B$ for all such $i$, then, given $\eps>0$ and $N_0\in\N$, there exist $N_0<N_1<\cdots<N_r$ such that
\[
 \left\|\frac1r\sum_{j=1}^r g_{N_j}\right\|<B+\eps.
\]
\end{lem}
\begin{proof}
Take $r$ so large that $\sup_N\norm{g_N}/r<\eps/2$ and put $M_0=0$. Having chosen $M_{j-1}$, take $N_j>N_{j-1}$ such that
\[
 |g_{N_j}(i)|<B+\eps/2
 \qquad (1\le i\le M_{j-1}\ \text{or}\ i=\omega).
\]
Then choose $M_j>M_{j-1}$ so that the same inequality holds for $i>M_j$. For any fixed $i$ at most one summand can violate this inequality, namely the one for which $M_{j-1}<i\le M_j$. This proves the assertion.
\end{proof}

\begin{lem}\label{hit}
Let $m\ne l$, $0\le\lambda\le1$ and $\lambda\theta_l\le\theta_m$. There exists $1\le i<\omega$, such that
\begin{equation}\label{hitineq}
 |\alpha_{i,m}-\lambda\alpha_{i,l}|>
 B:=\frac{V+2\lambda\theta_l}{D_m}.
\end{equation}
\end{lem}
\begin{proof}
Put $u=\lambda\theta_l$, $p=\theta_m$ and $f_N=h_{m,N}-\lambda h_{l,N}$. Suppose that the assertion fails. Then the pointwise limits of $T(f_N)$ have modulus at most $B$, including the limit $p-u$ at $\omega$, since $0\le p-u<1<B$.

Fix $s>B$. By Lemma~\ref{avg}, for each $N_0$ there is an arithmetic mean $\av$ of finitely many $f_N$, $N>N_0$, such that $\norm{T(\av)}<s$. Each such mean has norm one and is equal to $1$ on a neighbourhood of $p_m$. Moreover, $L(\av)\to p-u$ as $N_0\to\infty$. Applying \eqref{local} to $\av$ and letting first $N_0\to\infty$ and then $s\downarrow B$, we get
\[
\begin{aligned}
 2B&\le (B+1)p-2u+(B-1)(\rho-Q+p)\\
 &< 2Bp-2u+(B-1)V=2B,
\end{aligned}
\]
since $BD_m=V+2u$ and $D_m=V-2+2p$.
\end{proof}

\step{Step 3. Prescribing signs in the image}
We adapt the choice of signs in the proof of \cite[Lemma~5.6]{KP}.
We shall need to control a linear combination of two endpoint
coefficients at a single coordinate. Let $g\in c$ be equal to $1$ except at finitely many coordinates, at which we prescribe values in $\{-1,1\}$. Set
\[
 \varphi=T^{-1}(g),\qquad d_j=1-\varphi(p_j),\qquad
 H(B)=2-\frac{t-1}{B}\quad (B>0).
\]
Then $\norm\varphi\le1$, $0\le d_j\le2$ and $L(\varphi)=1$. By continuity at the endpoints,
\[
 \lim_{N\to\infty}\left\|\varphi+\sum_{j=0}^{k-1}d_j h_{j,N}\right\|=1.
\]
Applying $L$ yields
\begin{equation}\label{budget}
 \sum_{j=0}^{k-1}\theta_j d_j\le Q-1.
\end{equation}

Suppose $A=\alpha_{i,m}-\lambda\alpha_{i,l}$, where $m\ne l$, $1\le i<\omega$ and $\lambda\ge0$. If $|A|>B>0$, prescribe $g(i)=-\sgn A$. We claim that
\begin{equation}\label{signrule}
 d_l\ge\lambda\,\frac{t-1}{B}\quad\Longrightarrow\quad d_m>H(B).
\end{equation}
Indeed, put $s=(t-1)/B$. If $d_l\ge\lambda s$ and $d_m\le2-s$, then $\varphi(p_m)-s$ and $\varphi(p_l)+\lambda s$ both belong to $[-1,1]$. Thus the functions
\[
 u_N=\varphi-s(h_{m,N}-\lambda h_{l,N})
\]
satisfy $\limsup_N\norm{u_N}\le1$, whereas
\[
 \rho\ge\lim_{N\to\infty}|T(u_N)(i)|=1+s|A|>t.
\]
In particular, taking $\lambda=0$ in Lemma~\ref{hit} gives, for each $m$, a coordinate $i_m$ with $|\alpha_{i_m,m}|>C_m$. By \eqref{signrule} we can ensure $d_m>H(C_m)$ simultaneously for any indices $m$ for which the corresponding $i_m$ are pairwise distinct.

\endgroup
\subsection{The case \texorpdfstring{$k\ge4$}{k at least 4}}
We have $r=Q-x\ge3y$ and $Q-2x\ge2y$. If $Q-2x<W$, then
\[
 r=(Q-2x)+x\le\tfrac32(Q-2x)<\tfrac32 W<1.
\]
Thus in either case of \eqref{alt},
\[
 Q-1<x\le y<1/3.
\]
For $m\in\{0,1\}$ put $p=\theta_m$. Since $Q\ge3p$,
\[
 bD_m\le b(b-p)=3-bp<4(1-p).
\]
Consequently $C_m=1+2(1-p)/D_m>1+b/2=t/2$. By \eqref{rows},
$i_0\ne i_1$. Prescribe both signs as in Step~3. We obtain
$d_0,d_1>H(t/2)=2/t>1/2$, contrary to
\[
 Q-1\ge x d_0+y d_1>(x+y)/2\ge x.
\]

\subsection{The case \texorpdfstring{$k=3$}{k = 3}}
For three intervals the estimate $C_m>t/2$ need no longer follow
for $m=0,1$. We first consider the case where
the two corresponding coordinates must nevertheless be distinct.

\enlargethispage{10pt}
\step{Step 4. The case $x\le a$}
By \eqref{alt}, $Q-1<x$ and $2y\le r<1$. Therefore
\[
 \frac1{C_0}+\frac1{C_1}
 =\frac{2(b-r+y)}{t-x-r}
 \le\frac{2b-r}{t-a-r}
 \le\frac{2b-1}{t-a-1}
 =\frac32-\frac b4<\frac4t.
\]
Hence $C_0+C_1>t$ and $H(C_0)+H(C_1)>4/t>1$. Also $H(C_1)>0$, since $D_1\le b$ and $C_1=1+2(1-y)/D_1>1+1/b$. By \eqref{rows}, $i_0\ne i_1$. Prescribing both signs as in Step~3, we obtain
\[
 Q-1\ge x d_0+y d_1>x\big(H(C_0)+H(C_1)\big)>x,
\]
a contradiction.

\step{Step 5. The case $x>a$}
By \eqref{alt}, $Q-2x<W$. Hence, for each $p=\theta_m$,
\[
 a<p<W,\qquad p>W-e/2,\qquad
 C_m=1+\frac{2(1-p)}{D_m}>1+a,
\]
where the last inequality follows from $2p<Q$ and $D_m\le b<2$. Since $a=1-W$, we have $p(1-p)\ge aW=(b-1)/3$. Consequently,
\begin{equation}\label{simple}
 \begin{aligned}
 pH(C_m)
 &=(1-b)p+\frac{2(1+b)p(1-p)}{2+e}\\
 &\ge (1-b)p+\frac4{3(2+e)}
 \ge (1-b)p+\frac{2-e}{3}.
 \end{aligned}
\end{equation}
Summing and using \eqref{rows}, we get
\begin{equation}\label{sumH}
 \sum_{m=0}^2\theta_m H(C_m)
 \ge (1-b)Q+2-e=Q-1+(b-1)e>Q-1.
\end{equation}
If $i_0,i_1,i_2$ are pairwise distinct, Step~3 contradicts \eqref{budget}. Nor can all three coincide, since $\sum_m C_m>3(1+a)>t$.

It remains to consider the case where $i_m=i_{m'}=P$ and $i_l=R\ne P$, with $(m,m',l)$ a permutation of $(0,1,2)$. By \eqref{rows}, $C_m+C_{m'}<t$. For $(i,j)=(m,m'),(m',m)$ put $p=\theta_l$ and
\begin{equation}\label{parameters}
 \widehat B_i=t-C_j>C_i,\qquad
 \lambda_i=\frac{\widehat B_iD_i-V}{2p}.
\end{equation}
We shall verify below that
\begin{equation}\label{checks}
 0\le\lambda_i<\tfrac12,\qquad
 \lambda_i\,\frac{t-1}{\widehat B_i}\le H(C_l).
\end{equation}
As $\lambda_i p<W/2<a<\theta_i$, Lemma~\ref{hit} yields a coordinate $J_i$ such that
\[
 |\alpha_{J_i,i}-\lambda_i\alpha_{J_i,l}|>\widehat B_i.
\]
The choice of $\widehat B_i$ rules out $P$. Indeed, at $P$ the modulus is at most $\rho-|\alpha_{P,j}|<t-C_j=\widehat B_i$, so $J_i\ne P$. Moreover, $J_m\ne J_{m'}$. Otherwise, writing $J=J_m=J_{m'}$, we would have
\[
 \begin{aligned}
 t&<\widehat B_m+\widehat B_{m'}\\
 &<|\alpha_{J,m}|+|\alpha_{J,m'}|+
       (\lambda_m+\lambda_{m'})|\alpha_{J,l}|\le\rho.
 \end{aligned}
\]
Interchanging $m$ and $m'$ if necessary, assume that $J_m\ne R$. Choose $g$ to be equal to $1$ except possibly at the three distinct coordinates
\[
 \begin{aligned}
 g(P)&=-\sgn\alpha_{P,m'},\qquad
 g(R)=-\sgn\alpha_{R,l},\\
 g(J_m)&=-\sgn(\alpha_{J_m,m}-\lambda_m\alpha_{J_m,l}).
 \end{aligned}
\]
By \eqref{signrule} at $P$ and $R$ we have $d_{m'}>H(C_{m'})$ and $d_l>H(C_l)$. Now \eqref{checks} allows us to apply \eqref{signrule} at $J_m$, giving $d_m>H(\widehat B_m)>H(C_m)$. This contradicts \eqref{budget} and \eqref{sumH}.

To prove \eqref{checks}, use $D_i+D_j\le2(b-p)$ and $\widehat B_i+C_j=t$ in \eqref{parameters} to get
\begin{equation}\label{slope}
 0<\frac{p\lambda_i}{\widehat B_i}
 =\frac12\left(D_i+D_j-V\left(\frac1{\widehat B_i}+\frac1{C_j}\right)\right)
 \le b-p-\frac{2V}{t}.
\end{equation}
Since $p>W-e/2$ and $2/t>1/2$, the last expression is less than $2W-4/t=a(3b-5)<a/5$. Hence $\lambda_i<\widehat B_i/5<1/2$, as $C_j>1+a$. Finally, \eqref{simple} and \eqref{slope} give
\[
 \begin{aligned}
 p\left(H(C_l)-\lambda_i\,\frac{t-1}{\widehat B_i}\right)
 &\ge (1-b)p+\frac{2-e}{3}-(t-1)\left(b-p-\frac{2V}{t}\right)\\
 &> \frac{11b-19+(6b-10)e}{3}>0.
 \end{aligned}
\]
The penultimate inequality follows by substituting $p>W-e/2$ and $V=2+e$. This completes the proofs of Theorems~\ref{heightone} and~\ref{main}.\hfill$\square$

\begin{flushright}
\itshape
Amen\\*
Carpe diem.
\end{flushright}

\clearpage
\linespread{1.04}\selectfont

\end{document}